\documentclass[11pt,a4paper]{article}
\usepackage[T1]{fontenc}
\usepackage{lmodern,amsmath,amssymb,amsthm,booktabs,microtype,enumitem}
\usepackage[margin=23mm,top=22mm,bottom=22mm,headheight=14pt,headsep=6mm]{geometry}
\usepackage{tikz,fancyhdr}
\usepackage[hidelinks,bookmarksnumbered]{hyperref}
\hypersetup{pdftitle={Subquartic graphs are strongly 20-edge-choosable},
pdfauthor={Kecai Deng and Gexin Yu},
pdfkeywords={strong edge-coloring, list coloring, induced matching, subquartic graph}}
\newtheorem{theorem}{Theorem}[section]
\newtheorem{claim}{Claim}
\newcommand{\arxiv}[1]{\href{https://arxiv.org/abs/#1}{arXiv:#1}}
\newcommand{\sli}{\chi'_{s,\ell}}
\newcommand{\siG}{\chi'_s}
\setlist{itemsep=2pt,topsep=4pt,leftmargin=*}
\begin{document}
\setlength{\abovedisplayskip}{7pt plus 2pt minus 2pt}
\setlength{\belowdisplayskip}{7pt plus 2pt minus 2pt}
\thispagestyle{plain}
\begin{center}
{\LARGE\bfseries Subquartic graphs are strongly 20-edge-choosable\par}
\medskip
{\large Kecai Deng\textsuperscript{1} and Gexin Yu\textsuperscript{2}\par}
\smallskip
{\small
\textsuperscript{1}School of Mathematical Sciences, Huaqiao University\\[3pt]
\textsuperscript{2}Department of Mathematics, William \& Mary, Williamsburg, VA 23185, USA\par}
\end{center}
\begin{abstract}
We prove that every simple graph of maximum degree at most four is strongly $20$-edge-choosable. The bound is sharp and implies the Erd\H{o}s--Ne\v{s}et\v{r}il conjecture for $\Delta=4$. Our proof uses a weighted double count of two-step walks generated by reversible recolorings.
\end{abstract}


\section{Introduction}
All graphs are finite and simple. Two edges \emph{see} each other if they share an end or an edge joins their ends, and \emph{miss} each other otherwise. A \emph{strong edge-coloring} partitions the edges into induced matchings. Erd\H{o}s and Ne\v{s}et\v{r}il~\cite{Erdos,FGST} conjectured that the strong chromatic index $\siG(G)$, the minimum number of colors in such a coloring, satisfies
\[
 \siG(G)\le \Delta^2+\lfloor\Delta/2\rfloor^2,\qquad \Delta=\Delta(G).
\]
Andersen~\cite{Andersen} and independently Hor\'ak, Qing and Trotter~\cite{HQT} proved the bound $10$ for subcubic graphs. For $\Delta=4$, Huang, Santana and Yu~\cite{HSY} proved the bound $21$. Recent preprints by Wu and Peng~\cite{WP} and Liu, Wang and Shao~\cite{LWS} give the conjectured bound $20$. For large $\Delta$, Molloy and Reed~\cite{MR} first improved the leading coefficient in the greedy bound $2\Delta^2-2\Delta+1$. Garcia, Lidick\'y and Methuku~\cite{GLM} proved the conjecture for all sufficiently large $\Delta$, and Cheng and Wang~\cite{CW} for $\Delta\ge1275$, both with computer assistance.

A graph $G$ is \emph{strongly $k$-edge-choosable} if it admits a strong edge-coloring from arbitrary lists $L(e)$ of size $k$. The least such $k$ is its \emph{list strong chromatic index} $\sli(G)$. The two indices are $5$ and $7$ for the Petersen graph~\cite{LMSS} and can differ for regular graphs of every degree at least three~\cite{KS}.

For subcubic graphs, Dai et al.~\cite{DWYY} proved $\sli(G)\le11$ and Lu\v{z}ar et al.~\cite{LMSS} improved this to $10$. For $\Delta=4$, Zhang et al.~\cite{ZCHMY} proved $\sli(G)\le22$ and Lu\v{z}ar et al.~\cite{announce} announced $\sli(G)\le21$.

\begin{theorem}\label{thm:main}
If $G$ is a graph with $\Delta(G)\le4$, then $\sli(G)\le20$.
\end{theorem}

Taking identical lists gives the conjectured bound for $\Delta=4$. To see sharpness, replace each vertex of a $5$-cycle by an independent pair and each edge by a $K_{2,2}$. All $20$ edges see one another.

We count certain two-step walks of a single blank edge by their middle and initial states. A uniqueness property of return walks (Claim~\ref{lem:rev}) lets us transfer weight to reverse walks so that, for each initial state and final edge, the intermediate edges of positive weight see one another. The weights balance overlaps caused by $4$-cycles against the extra moves they guarantee.

\section{Proof of Theorem~\ref{thm:main}}

First make $G$ $4$-regular by taking two copies and joining corresponding vertices of degree less than four. Repeat at most four times. Give new edges arbitrary $20$-lists, since a strong list coloring restricts to one of the original graph.

Suppose $G$ has a list assignment $L$ of size $20$ on each edge, but no strong $L$-edge-coloring. Let $F$ be an inclusion-minimal induced subgraph of the square $L(G)^2$ of the line graph that is not colorable from $L$. Call the edges in $V(F)$ \emph{selected}. All visibility is in $G$, including through unselected or uncolored edges.

Let $d(e)$ be the number of edges of $G$ that see $e$ (excluding $e$), and let $c(e)$ be the number of $4$-cycles containing $e$. By the minimality of $F$, every selected edge $e$ has $d_F(e)\ge20$. 

\begin{claim}\label{lem:loss}
For every edge $e$, $d(e)\le24-c(e)$. Moreover,
\begin{enumerate}[label=(\roman*)]
\item If a selected edge lies on a triangle, then it sees exactly $20$ edges, all selected.
\item If a selected edge is incident with a vertex of a triangle, then none of the triangle edges lies on a $4$-cycle.
\end{enumerate}
\end{claim}
\begin{proof}
Let $e=uv$, $X=(N_G(u)\cup N_G(v))\setminus\{u,v\}$, and $b=|N_G(u)\cap N_G(v)|$. Counting the six other edges at $u,v$ and then the remaining incidences at $X$, we have
\[
 d(e)=6+3(6-2b)+2b-|E(G[X])|=24-4b-|E(G[X])|.
\]
If $b=0$, the edges in $G[X]$ count precisely the $4$-cycles through $e$ and the triangles at its ends. Otherwise only edges between two common neighbors can count twice toward $c(e)$, and $\binom b2\le4b$. Thus $d(e)\le24-c(e)$.

If a selected edge lies on a triangle, then $20\le d_F(e)\le d(e)$ forces $b=1$ and $X$ independent, proving (i). Thus all edges of the triangle are selected and none lies on a $4$-cycle.

Suppose $f$ is selected with just one end in a triangle $T$ with no selected edge. Since $f$ sees three unselected edges, by (i) it lies on no triangle. The formula for $b=0$ gives $20\le d_F(f)\le d(f)-3\le20-c(f)$, as there is a triangle at an end of $f$. Hence $c(f)=0$ and all six edges with exactly one end in $T$ are selected. None of the six lies on a $4$-cycle by the same argument. Since every $4$-cycle through an edge of $T$ uses one of the six, (ii) follows.
\end{proof}

\begin{claim}\label{prop:common}
No edge of a copy of $K_{3,3}$ or $K_{3,3}-e$ is selected.
\end{claim}
\begin{proof}
Let $H$ be an induced subgraph of $L(G)^2$ containing a selected edge. By minimality, color all selected edges outside $V(H)$. The remaining list $A(e)$ of a selected edge $e\in V(H)$ has size at least $20-d(e)+d_H(e)$. Thus by Claim~\ref{lem:loss},
\begin{equation}\label{eq:ext}
 |A(e)|\ge d_H(e)-4+\min\{4,c(e)\}.
\end{equation}
Give unselected edges lists satisfying~\eqref{eq:ext}. An $A$-coloring of $H$ would complete $F$.

For $n=|V(H)|$, we may take an uncolorable assignment satisfying~\eqref{eq:ext} from a palette of $n-1$ colors (the small pot lemma~\cite{Kierstead,RS}). Indeed, match as many lists as possible to distinct colors. From unmatched lists follow all colors to their owners, repeating as in Hall's Theorem~\cite{Hall}. No free color is reached, or an augmenting path increases the matching. The reached lists use at most $n-1$ colors and are uncolorable, as all other lists have representatives outside their union. Enlarge the union to $n-1$ colors and give it to unreached vertices. This preserves~\eqref{eq:ext} since $d_H(e)\le n-1$. Thus among mutually missing edges with list sum at least $n$, two can receive a common color.

Suppose some edge of a $K_{3,3}$ is selected. The nine edges see one another and each lies on four $4$-cycles, so all nine are selected, see only selected edges and lie on no further $4$-cycle. The three additional edges at one part have distinct outer ends, since a coincidence gives a fifth $4$-cycle. By Claim~\ref{lem:loss}, no edge lies within a part or joins such an outer end to the opposite part.

If two outer ends are adjacent, add their joining edge to the nine edges to form $V(H)$. It sees exactly six of the nine and has at least two colors by~\eqref{eq:ext}. Repeat a color on it and a missed edge with at least eight colors. Color the two remaining missed edges first, then the six edges with at least nine original colors greedily, a contradiction.

Otherwise add the three additional edges to the nine edges to form $V(H)$. They miss one another and have at least five colors each. Repeat a color on two, color the third and finish the nine edges greedily from at least $11-2=9$ colors each, a contradiction.

Now suppose a $K_{3,3}-e$ with parts $\{a,b,c\}$ and $\{x,y,z\}$, missing $cz$, contains a selected edge. By the preceding case $cz\notin E(G)$. Let $E$ be its eight edges and $C=\{ax,ay,bx,by\}$. The edges in $E$ see one another and each belongs to at least two $4$-cycles, so at most two of them are unselected. Some edge of $C$ is selected, and since it lies on at least three $4$-cycles, at most one of $E$ is unselected. No edge within a part is possible, as it would put two edges of $E$ on triangles, contrary to Claim~\ref{lem:loss}.

Let $A,B,X,Y$ be the fourth neighbors of $a,b,x,y$, respectively. Put $P=N_G(c)\setminus\{x,y\}$ and $Q=N_G(z)\setminus\{a,b\}$. Take $V(H)$ to consist of $E$ and the eight additional edges
\[
 aA,\ bB,\ xX,\ yY,\ cp\ (p\in P),\ zq\ (q\in Q).
\]
By~\eqref{eq:ext}, every edge of $C$ has at least $15-4+3=14$ colors, as it sees the other fifteen edges. The edge $az$ has at least $7+6-4+2=11$ colors (it sees the four edges $aA,bB,xX,yY$ and both $zq$ as well as the seven other edges of $E$). Each $cp$ has at least $6+3-4=5$ colors (it sees six edges of $E$, the other additional edge at $c$, and $xX,yY$). Symmetric bounds hold for $bz,cx,cy,zq$.

If $P\ne Q$, take $p\in P\setminus Q$. Then $cp$ misses $az$ or $bz$, as otherwise $p$ is adjacent to both $a,b$, giving a $K_{3,3}$ containing a selected edge. Symmetrically $zq$ for $q\in Q\setminus P$ misses $cx$ or $cy$. Thus there are two disjoint pairs of mutually missing edges, each with list sum at least sixteen.

Suppose $P=Q$. Each $cp,zp$ sees the eight edges of $E$, three other additional edges at $c,z$, and two of $aA,bB,xX,yY$. Each lies on a $4$-cycle, giving ten colors. Each of $aA,bB,xX,yY$ sees $E$ and four additional edges at the opposite part, giving at least eight colors. The sets $P,\{A,B\},\{X,Y\}$ are disjoint by Claim~\ref{lem:loss}, as intersections give triangles on $4$-cycle edges incident with selected edges.

Equalities $A=B$ and $X=Y$ cannot both hold, as they give a fifth $4$-cycle on every edge of $C$. Thus each $p\in P$, already adjacent to $c,z$, misses one of $A,B,X,Y$. If $p$ misses $A$, then $cp$ and $aA$ miss each other. Similarly we get $cp,bB$, $zp,xX$, or $zp,yY$ if $p$ misses $B,X$, or $Y$, respectively. With four distinct ends each $p$ misses at least two, giving two disjoint pairs of mutually missing edges with list sum at least eighteen each. With a repeated end every edge of $C$ lies on at least four $4$-cycles and has all fifteen colors, so one pair suffices.

Repeat a color $\alpha$ on one pair. If every list on $C$ contains all fourteen other colors, stop precoloring. Otherwise choose a color $\beta\ne\alpha$ missing from a list on $C$. A second pair then exists. Use $\beta$ on one of its edges if possible. If neither list contains $\beta$, they share at least $16-14=2$ colors, so give both edges a common color other than $\alpha$.

Finish $H-C$ greedily, taking the remaining additional edges first. Each has at least its degree in $H-C$ colors and sees both edges of at least one of the pairs $az,bz$ and $cx,cy$. At most one edge of each pair has been colored, leaving an uncolored neighbor when each additional edge is colored. The four edges $az,bz,cx,cy$ have two spare colors by~\eqref{eq:ext}.

Since $\alpha$ is repeated, at most eleven colors are used outside $C$, leaving at least three colors on each edge of $C$. A second repeated color leaves at least four on each, and using $\beta$ leaves at least four on the list missing it. If we stopped after one pair, all four lists contain the fourteen colors other than $\alpha$, of which at most ten were used. Color $C$ greedily, leaving a largest list last. This colors $H$, a contradiction.
\end{proof}

A \emph{state} is a proper list coloring of $F$ with one selected edge $e$ left blank. By minimality any selected edge can be the \emph{blank}. Every color of $L(e)$ occurs on an edge seen by $e$. Call such an edge \emph{available} if its color is in $L(e)$ and occurs only once among neighbors of $e$ in $F$. Let $U$ be the set of available edges. Every other color of $L(e)$ occurs at least twice among the neighbors of $e$ in $F$. Thus
\begin{equation}\label{eq:avail}
 d_F(e)\ge |U|+2(20-|U|),\qquad |U|\ge40-d_F(e)\ge16+c(e),
\end{equation}
where the last inequality follows from Claim~\ref{lem:loss}.

For $f\in U$, the move $e\to f$ transfers the color of $f$ to $e$ and leaves $f$ blank. It is reversible, since no other neighbor of $f$ had its color.

In a state $\varphi$ with blank $e$, fix a selected edge $g$ seen by $e$. Let $Y$ be a nonempty set of intermediate edges $f$ for which $e\to f\to g$ is possible. On $(e,f,g)$ the colors change as follows, where $\alpha=\varphi(f)$ and $\beta=\varphi(g)$.
\[
 (-,\alpha,\beta)\longrightarrow (\alpha,-,\beta)\longrightarrow (\alpha,\beta,-).
\]
In particular, $\beta\in L(f)$ and $g$ is the unique neighbor of $f$ originally colored $\beta$. The colors on $Y\cup\{g\}$ are distinct, since the edges of $Y$ are available and see $g$.

\begin{claim}\label{lem:rev}
If $f,f'\in Y$ are distinct and $f$ does not see $f'$, then, after $e\to f\to g$, the only way to return the blank to $e$ in two moves is through $f$.
\end{claim}
\begin{proof}
After $e\to f\to g$, the color $\beta$ has moved from $g$ to $f$, which misses $f'$. Thus $f'$ sees no $\beta$. A move $g\to f'$ would allow us to give $f'$ the color $\beta\in L(f')$, completing the coloring of $F$.

Suppose we return by $g\to h\to e$ with $h\notin\{f,f'\}$. The four moves change the colors only on $(f,g,h)$ from $(\alpha,\beta,\varphi(h))$ to $(\beta,\varphi(h),\alpha)$. Since $h$ sees both $e$ and $g$, availability of $f'$ at $e$ gives $\varphi(h)\ne\varphi(f')$ and properness gives $\varphi(h)\ne\beta$. Thus $f'$ is still the only neighbor of $e$ colored $\varphi(f')$ and still sees no $\beta$. Move its color to $e$ and give $f'$ the color $\beta$, a contradiction.
\end{proof}

\begin{figure}[htbp]
\centering
\begin{tikzpicture}[every node/.style={font=\small},line cap=round]
\foreach \step/\ttl in {0/Start,1/Middle,2/End}{
 \begin{scope}[xshift=\step*5cm]
 \coordinate (u) at (0,0);
 \coordinate (x) at (1.45,0);
 \coordinate (p) at (3,0);
 \coordinate (i) at (-.95,1);
 \coordinate (j) at (-.95,-1);
 \draw[gray,line width=.65pt] (u)--(x);
 \draw[line width=1pt] (i)--node[above right] {$e$}(u)--node[below right] {$g$}(j);
 \draw[line width=1pt] (x)--node[above] {$f$}(p);
 \ifcase\step
  \draw[white,line width=2.2pt] (i)--(u);
  \draw[dashed,line width=1.1pt] (i)--(u);
 \or
  \draw[white,line width=2.2pt] (x)--(p);
  \draw[dashed,line width=1.1pt] (x)--(p);
 \or
  \draw[white,line width=2.2pt] (u)--(j);
  \draw[dashed,line width=1.1pt] (u)--(j);
 \fi
 \foreach \pt/\lbl/\pos in {i/i/left,j/\ell/left,u/u/left,x/x/below,p/p/right}
    \fill (\pt) circle(1.8pt) node[\pos] {$\lbl$};
 \node at (1.15,1.1) {\itshape\ttl};
 \end{scope}
}
\end{tikzpicture}
\caption{A walk centered at $u$. The dashed edge is blank.}
\label{fig:walk}
\end{figure}
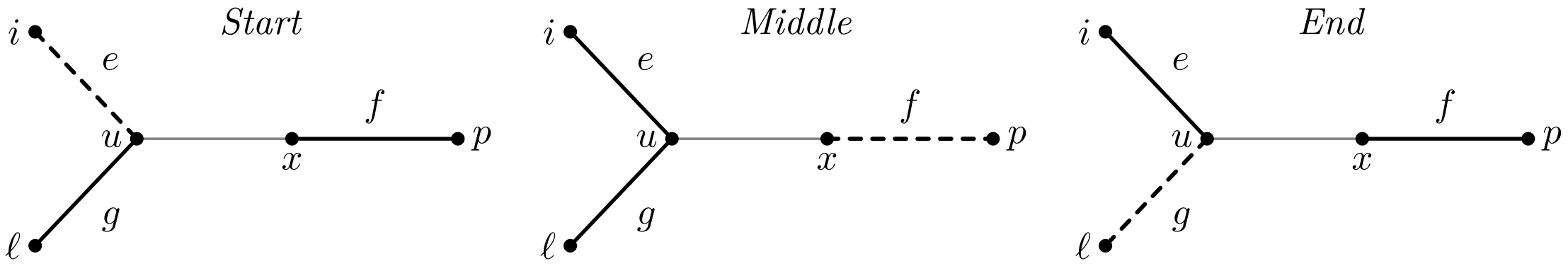

We are now ready for the counting argument. We count only two-move walks of the form
\[
 ui\longrightarrow xp\longrightarrow u\ell,
 \qquad i\ne\ell,\quad x\in N_G(u),\quad p\notin N_G(u)\cup\{u\},
\]
together with their initial states (see Figure~\ref{fig:walk}). Thus the first and last edges have a common end $u$ and the intermediate edge meets exactly one neighbor of $u$. The edge $ux$ may be unselected or one of $ui,u\ell$.

Fix a middle state and write its blank as $xp$ in both orders. For each $u\in N_G(x)\setminus(N_G(p)\cup\{p\})$, every pair of distinct available edges at $u$ gives two walks, one the reverse of the other, by moving to either edge to recover the initial state. Each reverse pair determines $u$ and hence the order of $x,p$. In the absence of triangles and $4$-cycles, every available edge occurs at exactly one of six such vertices. Giving each reverse pair weight four yields a total weight of at least $8\cdot16-6\cdot12=56$ per middle state, since $4\binom a2\ge8a-12$ for each nonnegative integer $a$. On the other hand, there are at most six possible final edges per initial state, three at each end of the blank. Thus a bound of nine per final edge would suffice.

To count in general, put $I=\{i,\ell\}$ and $S=N_G(p)\cap N_G(u)$. Give the reverse pair total weight
\[
 w=\begin{cases}
 4, & |S|=1,\\
 2+\mathbf{1}_{x\in I}-\mathbf{1}_{r\in I}, & S=\{x,r\},\\
 1, & |S|=3,\\
 0, & |S|=4.
 \end{cases}
\]
Here $\mathbf{1}_{v\in I}$ is one if $v\in I$ and zero otherwise. Each $r\in S\setminus\{x\}$ gives a $4$-cycle $uxpru$, increasing the available-edge bound in~\eqref{eq:avail}. For $S=\{x,r\}$, the correction rewards $ux$ and discounts the opposite edge $ur$.

Split the pair weight equally. For a fixed initial state and final edge, let $Y$ be the intermediate edges of the walks counted. Transfer the share of each intermediate that misses some edge in $Y$ to the reverse walk. By Claim~\ref{lem:rev}, the receiving walk is alone for its initial state and final edge. The reverse pair total stays unchanged.

\medskip
\noindent\textbf{Counting by the middle state.}
Fix a state with blank $e=uv$. If $e$ lies on a triangle, all $20$ edges it sees are available by Claim~\ref{lem:loss}. Exclude the common neighbor. The four remaining neighbors each give four available edges with no $4$-cycle deduction, yielding $4\cdot4\binom42=96$.

Otherwise all six neighbors other than $u,v$ are possible centers. Let $a_x$ count available edges incident with $x$ and let $j$ count available edges opposite $e$ on $4$-cycles. Each available edge meets a center, and these $j$ meet two. By~\eqref{eq:avail},
\[
 \sum_x a_x\ge |U|+j\ge16+c(e)+j.
\]
At $x$ put $a=a_x$. Of the $h$ cycles of length four containing $e$ and $x$, let $b$ have available opposite edge. Then $b\ge a+h-4$. We claim the weight of reverse pairs at $x$ is at least
\[
 8a-12-4h-4b.
\]
For $h=0$ we have already seen this. For $h=1$ only $a=3,4$ matter. If $a=3$, the three pairs weigh at least eight when $b=0$ (two use the edge joining $x$ to an end of $e$), and at least four otherwise (at most two use the opposite edge). At $a=4$ the corrections cancel, giving twelve. For $h\ge2$ the required bound is at most $4(a+1-2h)$, positive only at $(a,h)=(4,2)$, where the six pairs have weight six.

Each $4$-cycle contributes twice to $\sum h$ and each available opposite edge twice to $\sum b$. Hence the total weight of reverse pairs at the middle state is at least
\begin{equation}\label{eq:middle}
 8\sum_x a_x-72-8(c(e)+j)\ge56.
\end{equation}

\medskip
\noindent\textbf{Counting by the initial state.}
Fix an initial state with blank $ui$ and a final edge $u\ell$. A lone walk weighs at most four. Otherwise, by Claim~\ref{lem:rev}, no walk receives a transfer. Only intermediate edges seeing all other intermediates contribute, and these see one another.

Let $P$ be the set of their ends $p$ outside $N_G(u)\cup\{u\}$, discarding vertices whose edges have weight zero. For $p\in P$, write $S_p=N_G(u)\cap N_G(p)$. Call $p$ a singleton if $|S_p|=1$. Each $p$ contributes at most two. A singleton weighs two, the two possible contributions for $|S_p|=2$ sum to two, and a triple contributes at most $3/2$. Hence we may assume $|P|\ge5$.

By Claim~\ref{lem:loss}, $G[N_G(u)]$ consists of matching edges and isolates. A vertex of $P$ adjacent to a matched vertex must be a singleton, as otherwise a $4$-cycle meets a triangle edge. By Claim~\ref{prop:common}, if two vertices have three common neighbors, no third vertex outside these five can meet two of the three when one of the resulting eight edges is selected.

No pair $x,y$ occurs in both $S_p$ and $S_q$ for distinct $p,q$. Otherwise $x,y$ share $u,p,q$. No third neighbor of $u$ meets $p$ or $q$, by Claim~\ref{prop:common} (if an intermediate edge at $p$ or $q$ uses a third neighbor, that very edge completes the forbidden configuration). Every vertex in $P$ meets $x$ or $y$, since otherwise it must meet both $p,q$, giving the same forbidden configuration. Only two further incidences at $x,y$ remain, so $|P|\le4$, a contradiction.

Cyclically order each nonsingleton $S_p$ and assign the contribution of $xp$ to the successor of $x$. No vertex of $N_G(u)$ receives two positive contributions. Indeed two contributing sets would intersect only there, so the contributing edges at $p,q$ have distinct isolated ends in $N_G(u)$ and must see each other via $pq$. This gives a triangle on $p,q$ and the common neighbor, with a selected incident edge and a $4$-cycle on a triangle edge, contrary to Claim~\ref{lem:loss}. By the weight formula, each vertex in $I$ receives at most one and any other at most $3/2$. Thus with at most two singletons the total weight is at most $2\cdot2+2\cdot1+2\cdot3/2=9$.

Now choose three singletons and group them by the components of $G[N_G(u)]$ containing their unique neighbors. Three groups give a triangle of singletons. Any other vertex of $P$ can meet at most one triangle vertex by Claim~\ref{lem:loss}, so visibility requires neighbors in at least two of those groups. Such a nonsingleton meets only isolates. Even one adjacency now gives a $4$-cycle through a triangle edge via a shared neighbor. Only a vertex using all three neighbors can be added, and only one such vertex is possible, contradicting $|P|\ge5$.

Hence two singletons belong to one group. If their unique neighbor is an isolate $x$ in $G[N_G(u)]$, at least two vertices of $P$ avoid $x$ and meet both singletons. They cannot share a neighbor in $N_G(u)$ by Claim~\ref{prop:common}, nor be adjacent by Claim~\ref{lem:loss} (two triangles share an edge). Thus their intermediate edges have adjacent ends in $N_G(u)$.

In either case some matching edge of $G[N_G(u)]$ supplies neighbors for two singletons. Partition $P$ into vertices adjacent to its ends and those avoiding both. All edges between the two sets are present. Each end has only two neighbors outside $N_G(u)\cup\{u\}$, so the second set is nonempty. Each vertex of $P$ has a neighbor in $N_G(u)$, so each set has size at most three. Thus one set has three vertices and the other at least two. Each set uses at most two neighbors of $u$, so two of the three vertices have selected intermediate edges to the same neighbor, giving a $K_{3,3}-e$ with a selected edge, a contradiction to Claim~\ref{prop:common}.

Thus every final edge contributes at most nine, giving at most $54$ per initial state, whereas~\eqref{eq:middle} gives at least $56$ per middle state. Summing over all states yields a contradiction. This completes the proof of Theorem~\ref{thm:main}. \hfill$\square$

\section*{Declaration of generative AI use}
The authors thank OpenAI for providing the research workspace and access to ChatGPT 6.3 Astra. The authors used ChatGPT 6.3 Astra and Codex to develop the arguments, test local configurations, check calculations and prepare the manuscript. The proof does not require computer enumeration. 
The authors have independently verified all the proofs and take full responsibility for the contents of this paper.

\end{document}